\documentclass[a4paper, reqno, 12pt]{amsart}
\usepackage[english]{babel}
\usepackage[T1]{fontenc}
\usepackage{mathptmx,amsmath,amssymb}
\usepackage{amsthm}
\usepackage{hyperref}
\usepackage{graphicx}
\usepackage{fullpage}
\usepackage{xcolor}

\newtheorem{theorem}{Theorem}[section]

\newtheorem{lemma}[theorem]{Lemma}

\theoremstyle{remark}
\newtheorem{remark}[theorem]{Remark}

\numberwithin{equation}{section}

\DeclareMathOperator{\cond}{cond}

\newcommand{\C}{\mathbb{C}}
\newcommand{\R}{\mathbb{R}}
\newcommand{\Z}{\mathbb{Z}}
\newcommand{\Dbar}{\overline{\mathbb{D}}}

\title{Exponential growth of the condition number of Newton interpolation on the unit circle}

\author{Do Van Toan \textit{$^1$}}
\author{Nguyen Ngoc Tu \textit{$^1$}}
\author{Phung Van Manh \textit{$^{1,2}$}}

\address{Do Van Toan}
\address{\textit{$^{1}$}~Department of Mathematics, Hanoi National University of Education, 136 Xuan Thuy, Cau Giay, Hanoi, Vietnam}
\email{toandv.math@gmail.com}

\address{Nguyen Ngoc Tu}
\address{\textit{$^{1}$}~Department of Mathematics, Hanoi National University of Education, 136 Xuan Thuy, Cau Giay, Hanoi, Vietnam}
\email{stu755121057@hnue.edu.vn}

\address{Phung Van Manh}
\address{\textit{$^{1}$}~Department of Mathematics, Hanoi National University of Education, 136 Xuan Thuy, Cau Giay, Hanoi, Vietnam}
\address{\textit{$^{2}$}~Institute of Natural Sciences, Hanoi National University of Education, 136 Xuan Thuy, Cau Giay, Hanoi, Vietnam}
\email{manhpv@hnue.edu.vn}


\begin{document}
	
	\begin{abstract}
		The stability of representations of univariate Lagrange interpolation polynomials in the complex plane is measured through a condition number. In this paper, we resolve two open problems posed by Phan, Le and Phung (Comput. Methods Funct. Theory 24 (2024), 427--440) concerning the global condition number $C_A(\Dbar, d)$ of the Newton formula at nodes on the unit circle. First, we prove their conjecture that for any $n+1$ distinct points $z_k = e^{i\theta_k}$ on the unit circle ordered monotonically by argument $(0 \le \theta_0 < \theta_1 < \dots < \theta_n < 2\pi)$, the condition number grows exponentially in $n$ without any spacing hypothesis: $C_A(\Dbar, d) \ge \alpha^n$ for all $n \ge 0$, where $\alpha = \exp\bigl(\frac{\log 2 \log 3}{8 + 12\log 2 + 2\log 3}\bigr) > 1$. Second, for the $n$-th roots of unity $U_n = \{e^{2k\pi i/n} : k = 0, \dots, n-1\}$ in increasing angular order, we determine the exact exponential growth rate of the condition number by proving that $\lim_{n\to\infty} C_{U_n}(\Dbar, d)^{1/n} = e^{2G/\pi}$, where $G$ is Catalan's constant, together with explicit polynomial prefactors for all $n \ge 4$.
	\end{abstract}
	
	\maketitle
	
	\section{Introduction}
	
	The univariate Lagrange interpolation polynomial admits several classical representations, among which the Lagrange formula and the Newton formula are the most important and widely used. While the Lagrange formula is independent of the ordering of the interpolation nodes and possesses favorable numerical stability, the Newton formula offers an efficient computational scheme and extends naturally to incremental and Hermite interpolation.
	
	Let $K$ be a compact subset of $\C$, and let $A = \{z_0, z_1, \dots, z_n\}$ be an ordered set of $n+1$ distinct interpolation nodes in $K$. For every function $f \in C(K)$, there exists a unique polynomial $\mathbf L[A;f]$ of degree at most $n$ such that $\mathbf L[A;f](z_j) = f(z_j)$ for $j = 0, \dots, n$. The Newton representation of $\mathbf L[A;f]$ is given by
	$$
	\mathbf L[A;f](z) = \sum_{k=0}^{n} d_k(f)\, w_k(z),
	$$
	where $d_k(f) = [z_0, \dots, z_k]f$ denotes the $k$-th divided difference of $f$ and
	$$
	w_0(z) = 1, \quad w_k(z) = \prod_{j=0}^{k-1} (z - z_j), \quad 1 \le k \le n+1.
	$$
	To quantify the stability of a general representation $\mathbf L[A;f](z) = \sum_{j=0}^n \beta_j(f) q_j(z)$ on a real interval $K = [a,b]$, Carnicer, Khiar and Pe\~na introduced in \cite{CKP2019} a pointwise and a global condition number and studied their properties. The same definitions extend verbatim to any compact set $K \subset \C$ (see \cite{TCM2024}): for the Newton representation, the pointwise condition number and the global condition number on $K$ are defined by
	\begin{equation}\label{eq:cond-def}
		\cond_A(z, d) := \sum_{k=0}^{n} \|d_k\|_\infty |w_k(z)|, \qquad C_A(K, d) := \sup_{z \in K} \cond_A(z, d),
	\end{equation}
	where $\|d_k\|_\infty := \sup_{f \in C(K),\, \|f\|_K = 1} |d_k(f)|$ is the norm of the continuous linear functional $d_k$ with respect to the uniform norm $\|f\|_K := \sup_{z \in K} |f(z)|$. As established in \cite[Section 3]{CKP2019} on $[a,b]$ and in \cite[Section 2]{TCM2024} on $K \subset \C$, one has the explicit expression
	\begin{equation}\label{eq:dk-norm}
		\|d_k\|_\infty = \sum_{j=0}^{k} \frac{1}{|w_{k+1}'(z_j)|}, \qquad k = 0, \dots, n.
	\end{equation}
	
	In \cite{CKP2019}, Carnicer et al.\ proved that the Lagrange formula achieves the optimal conditioning, which coincides with the Lebesgue function $\lambda_A(z)$ and globally with the Lebesgue constant $\Lambda(A, K)$. Consequently, any Newton representation satisfies $\Lambda(A, K) \le C_A(K, d)$, and its stability depends heavily on the ordering of the nodes. For $n+1$ equidistant nodes on $[a,b]$ in increasing order, Carnicer et al. showed in \cite[Corollary 12]{CKP2019} that the condition number of the Newton formula attains its maximum value $3^n$ at $x = b$. In order to reduce the rate of growth of the condition number for equally spaced nodes, they introduced the central ordering \cite{CKP2019b} and the inverse central ordering \cite{CKP2022}. In particular, the condition number corresponding to the inverse central ordering of $n+1$ equidistant nodes is uniformly bounded by $7 \cdot 2^n$ (see \cite[Theorem 3]{CKP2022}). Note, however, that since the Lebesgue constant of $n+1$ equidistant nodes grows asymptotically like $\frac{2^n}{e n \log(n + \gamma)}$ (where $\gamma$ is the Euler--Mascheroni constant), the condition number of the Newton formula at equidistant nodes necessarily grows exponentially in $n$ regardless of the ordering.
	
	Since Chebyshev and Chebyshev-like nodes have Lebesgue constants growing logarithmically in $n$, it was natural to ask whether the condition number of the Newton formula at these nodes also grows slowly. Surprisingly, Camargo \cite{Camargo2023} showed that this is false when the nodes are arranged monotonically. More precisely, he proved in \cite[Theorems 1 and 2]{Camargo2023} that for Chebyshev points in increasing order, the condition number of the Newton representation grows like $(\alpha_0 + o(1))^n$, where $\alpha_0 \approx 3.209912$, and that this estimate is sharp. Even more generally, Camargo proved in \cite[Theorem 4]{Camargo2023} that for \emph{any} family of nodes in $[a,b]$ ordered monotonically, the condition number of the Newton formula grows exponentially in $n$. On the other hand, numerical evidence in \cite{Camargo2020, Camargo2023} indicates that using Leja orderings of Chebyshev points drastically reduces the conditioning, echoing Reichel's classical result \cite{Reichel1990} that the operator condition number of Newton interpolation at Leja points for a fairly general compact set $K \subset \C$ grows subexponentially. The first explicit family of nodes in $[-1,1]$ proved to have a polynomially growing Newton condition number was obtained by Dinh et al. \cite{DLPN2022}: using the structure of $\Re$-Leja sequences (real projections of Leja sequences for the closed unit disk $\Dbar$), they proved in \cite[Theorem 3.3]{DLPN2022} that the condition number at the first $n$ points of an $\Re$-Leja sequence is bounded by $n^5(5\log n - 1)$ for $n \ge 3$, and applied this result to construct multivariate interpolation nodes in $[-1,1]^d$ with polynomial conditioning.
	
	In \cite{TCM2024}, Phan et al. investigated the condition number $C_A(\Dbar, d)$ of the Newton formula on the closed unit disk $\Dbar := \{z \in \C : |z| \le 1\}$ when the interpolation nodes lie on the unit circle $\partial\Dbar$. Exploiting the structure of Leja sequences for $\Dbar$ together with Ouna\"ies's sharp Lebesgue constant bound $\Lambda(E_n, \Dbar) \le n$ in \cite{Ounaies2017}, they proved in \cite[Theorem 2 and Proposition 4]{TCM2024} that the condition number at the first $n$ points $E_n$ of a Leja sequence for $\Dbar$ grows polynomially, satisfying
	$$
	\frac{n}{2} < C_{E_n}(\Dbar, d) \le \frac{n^3 + 2n - 3}{3}, \quad n \ge 3.
	$$
	They also established lower bounds for arbitrary and monotonically ordered nodes on the unit circle. Using a theorem of Beck \cite{Beck1991} on a problem of Erd\H{o}s, they showed in \cite[Proposition 2]{TCM2024} that $C_A(\Dbar, d) > n^c$ for any $n+1$ distinct nodes on $\partial\Dbar$, where $0 < c < 1$ is an absolute constant. For nodes $z_k = e^{i\theta_k}$ whose arguments increase monotonically in $[0, 2\pi)$ and satisfy the spacing condition $\theta_{j+1} - \theta_j \le \frac{2\pi\delta}{n}$ for some $\delta > 0$, they proved in \cite[Proposition 3]{TCM2024} that $C_A(\Dbar, d)$ grows exponentially in $n$. In particular, for the $n$-th roots of unity
	$$
	U_n := \{ \zeta^k : k = 0, \dots, n-1 \}, \qquad \zeta := e^{2\pi i/n},
	$$
	ordered by increasing argument, they deduced in \cite[Corollary 1]{TCM2024} that $C_{U_n}(\Dbar, d) > 2^{(n-1)/4}$, even though $\Lambda(U_n, \Dbar)$ grows only like $\log n$.
	
	At the end of \cite[Subsection 3.1]{TCM2024}, the authors formulated two open problems in Remark 2:
	\begin{enumerate}
		\item[(a)] Find sharp approximations to $C_{U_n}(\Dbar, d)$.
		\item[(b)] Remove the angular spacing hypothesis in \cite[Proposition 3]{TCM2024}; more precisely, prove that there exist absolute constants $\alpha > 1$ and $M > 0$ such that for any set $A = \{z_0, \dots, z_n\}$ of $n+1$ distinct points on the unit circle with $z_k = e^{i\theta_k}$ and $0 \le \theta_0 < \theta_1 < \dots < \theta_n < 2\pi$,
		$$
		C_A(\Dbar, d) \ge M \alpha^n.
		$$
	\end{enumerate}
	
	The purpose of the present paper is to resolve both problems. Our first main result resolves the second problem with $M = 1$ and an explicit base $\alpha > 1$, providing a complex unit-circle counterpart to Camargo's theorem \cite[Theorem 4]{Camargo2023} on $[a,b]$.
	
	\begin{theorem}\label{thm:monotone}
		Let $A = \{z_0, \dots, z_n\}$ be any set of $n+1$ distinct points on the unit circle with $z_k = e^{i\theta_k}$ and $0 \le \theta_0 < \theta_1 < \dots < \theta_n < 2\pi$. Then, for every $n \ge 0$,
		$$
		C_A(\Dbar, d) \ge \alpha^n, \quad \text{where}\quad \alpha= \exp\left(\frac{\log 2 \log 3}{8 + 12\log 2 + 2\log 3}\right) \approx 1.04199.
		$$
	\end{theorem}
	
	Our second main result addresses the first problem by determining the exact exponential growth rate of $C_{U_n}(\Dbar, d)$, together with explicit polynomial prefactors valid for all $n \ge 4$.
	
	\begin{theorem}\label{thm:roots}
		Let $U_n = \{e^{2k\pi i/n} : k = 0, \dots, n-1\}$ be the $n$-th roots of unity in increasing angular order, and let
		$$
		G := \sum_{r=0}^{\infty} \frac{(-1)^r}{(2r+1)^2} \approx 0.9159656
		$$
		be Catalan's constant. Then, for every integer $n \ge 4$,
		\begin{equation}\label{eq:roots-bounds}
			\frac{8}{e^2(1+\sqrt{2})^2}\, n^{-2}\, e^{\frac{2G}{\pi}n} \le C_{U_n}(\Dbar, d) \le \frac{e^3}{4}\, n^5\, e^{\frac{2G}{\pi}n}.
		\end{equation}
		In particular,
		$$
		\lim_{n\to\infty} C_{U_n}(\Dbar, d)^{1/n} = e^{2G/\pi} \approx 1.7916228.
		$$
	\end{theorem}
	
	The proofs of both theorems are completely elementary and self-contained. In Section 2, we prove Theorem \ref{thm:monotone} by combining the lower bound $\cond_A(z, d) \ge \sum_{k=0}^n |w_k(z)|$ from \cite{TCM2024} with a localized logarithmic averaging argument over an arc of the upper semicircle. In Section 3, we establish Theorem \ref{thm:roots} by comparing the logarithms of $|w_k(z)|$ and $\|d_k\|_\infty$ with the logarithmic sine and cosine integrals via elementary Riemann-sum bounds.  
	
	\section{Proof of Theorem \ref{thm:monotone}}
	
	We begin by establishing uniform lower bounds for a localized logarithmic average on the unit circle.
	
	\begin{lemma}\label{lem:h-bounds}
		For $\phi \in \R$, define
		$$
		h(\phi) := \frac{3}{\pi} \int_{\pi/3}^{2\pi/3} \log |e^{i\theta} - e^{i\phi}|\, d\theta.
		$$
		Then $h$ is a continuous $2\pi$-periodic function on $\R$ satisfying:
		\begin{enumerate}
			\item[(i)] $h(\phi) \ge -(1 + \log 2)$ for all $\phi \in \R$;
			\item[(ii)] $h(\phi) \ge \dfrac{\log 3}{4}$ for all $\phi \in [\pi, 2\pi]$.
		\end{enumerate}
	\end{lemma}
	
	\begin{proof}
		Observe that $|e^{i\theta} - e^{i\phi}| = 2\bigl|\sin\frac{\theta - \phi}{2}\bigr|$, which immediately implies that $h$ is $2\pi$-periodic. Writing $\phi = \frac{\pi}{2} + t$ and $\theta = \frac{\pi}{2} + s$, and then substituting $v = t - s$, we obtain
		\begin{equation}\label{eq:h-shift}
			h\!\left(\frac{\pi}{2} + t\right)
			= \frac{3}{\pi} \int_{-\pi/6}^{\pi/6} \log\!\left(2\left|\sin\frac{s - t}{2}\right|\right) ds
			= \frac{3}{\pi} \int_{t - \pi/6}^{t + \pi/6} \log\!\left(2\left|\sin\frac{v}{2}\right|\right) dv.
		\end{equation}
		Since the function $v \mapsto \log\bigl(2\bigl|\sin\frac{v}{2}\bigr|\bigr)$ is locally integrable on $\R$, its indefinite integral 
		$$F(x) := \int_0^x \log\bigl(2\bigl|\sin\frac{v}{2}\bigr|\bigr)\, dv$$ 
		is continuous on $\R$. By \eqref{eq:h-shift}, we have 
		\begin{equation}\label{eq:NewtLeib}
		h\bigl(\frac{\pi}{2} + t\bigr) = \frac{3}{\pi}\bigl(F(t + \pi/6) - F(t - \pi/6)\bigr),
		\end{equation}
		 so $h$ is continuous on $\R$. Moreover, the substitution $u = -v$ in \eqref{eq:h-shift} yields the symmetry relation
		\begin{equation}\label{eq:h-sym}
			h\!\left(\frac{\pi}{2} - t\right) = h\!\left(\frac{\pi}{2} + t\right), \qquad t \in \R.
		\end{equation}
		
		Next, let $t \in (0, \pi) \setminus \{\pi/6\}$. Then $t - \pi/6 \in (-\pi/6, 5\pi/6) \setminus \{0\}$ and $t + \pi/6 \in (\pi/6, 7\pi/6)$, so neither $t - \pi/6$ nor $t + \pi/6$ belongs to $2\pi\Z$. Since the function $v \mapsto \log\bigl(2\bigl|\sin\frac{v}{2}\bigr|\bigr)$ is continuous on $\mathbb R\setminus 2\pi\mathbb Z$, the function $F(x)$ is differentiable at $x=t \pm \pi/6$. Hence relation \eqref{eq:NewtLeib} along with the Fundamental Theorem of Calculus gives
		$$
		\frac{d}{dt}\, h\!\left(\frac{\pi}{2} + t\right)
		= \frac{3}{\pi} \log\frac{\bigl|\sin\frac{t + \pi/6}{2}\bigr|}{\bigl|\sin\frac{t - \pi/6}{2}\bigr|}
		= \frac{3}{2\pi} \log\frac{\sin^2\!\left(\frac{t + \pi/6}{2}\right)}{\sin^2\!\left(\frac{t - \pi/6}{2}\right)}>0,\quad t \in (0, \pi)\setminus \{\pi/6\},
		$$
		because $\sin^2\!\left(\frac{t + \pi/6}{2}\right)-\sin^2\!\left(\frac{t - \pi/6}{2}\right)= \frac{1}{2}\sin t > 0$. By continuity of $h$ at $t \in \{0, \pi/6, \pi\}$, it follows that the function $t \mapsto h\bigl(\frac{\pi}{2} + t\bigr)$ is strictly increasing on $[0, \pi]$.
		
		To prove (i), let $\phi \in \R$ be arbitrary. By $2\pi$-periodicity there exists $t \in [-\pi, \pi]$ such that $h(\phi) = h\bigl(\frac{\pi}{2} + t\bigr)$. Using \eqref{eq:h-sym} and the monotonicity on $[0, \pi]$, we have 
		$$h(\phi) = h\bigl(\frac{\pi}{2} + |t|\bigr) \ge h\bigl(\frac{\pi}{2}\bigr).$$ 
		From \eqref{eq:h-shift}, we can write
		\begin{align*}
			 h\!\left(\frac{\pi}{2}\right)
			&=\frac{3}{\pi} \int_{-\pi/6}^{\pi/6} \log\!\left(2\left|\sin\frac{v}{2}\right|\right) dv= \frac{6}{\pi} \int_{0}^{\pi/6} \log\!\left(2\sin\frac{v}{2}\right) dv \\
			&\ge \frac{6}{\pi} \int_{0}^{\pi/6} \log\!\left(\frac{3v}{\pi}\right) dv
			= \int_{0}^{1} \log\!\left(\frac{u}{2}\right) du\\
			&= -(1 + \log 2),
		\end{align*}
		where we use the elementary inequality $\sin\frac{v}{2} \ge \frac{3v}{2\pi}$ for $v \in [0,\pi/6]$ in the third relation. It follows that 
		$$h(\phi)\geq  h\!\left(\frac{\pi}{2}\right)\geq -(1 + \log 2).$$
		To prove (ii), let $\phi \in [\pi, 2\pi]$. If $\phi \in [\pi, 3\pi/2]$, then $\phi = \frac{\pi}{2} + t$ with $t \in [\pi/2, \pi]$. Hence $h(\phi) \ge h(\pi)$, because the function $t \mapsto h\bigl(\frac{\pi}{2} + t\bigr)$ is strictly increasing on $[0, \pi]$. Otherwise, if $\phi \in [3\pi/2, 2\pi]$, then $s := \phi - \frac{5\pi}{2} \in [-\pi, -\pi/2]$. By $2\pi$-periodicity and \eqref{eq:h-sym}, we have
		$$
		h(\phi) = h(\phi - 2\pi) = h\!\left(\frac{\pi}{2} + s\right) = h\!\left(\frac{\pi}{2} + |s|\right) \ge h(\pi),
		$$
		because $|s| \in [\pi/2, \pi]$. Finally, the definition of $h(\pi)$ and basic manipulations of integrals yield
		\begin{align*}
		h(\pi) 
		&=\frac{3}{\pi} \int_{\pi/3}^{2\pi/3} \log\left(2\bigl|\sin\frac{\pi-\theta}{2}\bigr|\right)\, d\theta= \frac{3}{\pi} \int_{\pi/3}^{2\pi/3} \log\!\left(2\sin\frac{u}{2}\right) du\\
		&=\frac{3}{\pi} \int_{\pi/3}^{\pi/2} \log\!\left(2\sin\frac{u}{2}\right) du+\frac{3}{\pi} \int_{\pi/2}^{2\pi/3} \log\!\left(2\sin\frac{u}{2}\right) du\\
		&=\frac{3}{\pi} \int_{\pi/3}^{\pi/2} \log\!\left(2\sin\frac{u}{2}\right) du+\frac{3}{\pi} \int_{\pi/3}^{\pi/2} \log\!\left(2\sin\frac{\pi -u}{2}\right) du\\
		&=\frac{3}{\pi} \int_{\pi/3}^{\pi/2} \left[\log\!\left(2\sin\frac{u}{2}\right) + \log\!\left(2\cos\frac{u}{2}\right)\right] du \\
		&= \frac{3}{\pi} \int_{\pi/3}^{\pi/2} \log(2\sin u)\, du.
	    \end{align*}
		Since $2\sin u \ge  \sqrt{3}$ for all $u \in [\pi/3, \pi/2]$, we conclude that
		$$
		h(\phi) \ge h(\pi) \ge \frac{3}{\pi} \cdot \left(\frac{\pi}{2} - \frac{\pi}{3}\right) \log\sqrt{3} = \frac{\log 3}{4},\quad \phi \in [\pi, 2\pi].
		$$
		 The proof is complete.
	\end{proof}
	
	\begin{proof}[Proof of Theorem \ref{thm:monotone}]
		When $n = 0$, we have $C_A(\Dbar, d) = 1 = \alpha^0$, so we assume that $n \ge 1$. Observe that the condition number is invariant under rotations, i.e., $C_{\tilde{A}}(\Dbar, d) = C_A(\Dbar, d)$, where $\tilde{A} := \{\tilde{z}_0, \dots, \tilde{z}_n\}$ with $\tilde{z}_k := e^{-i\theta_0} z_k = e^{i(\theta_k - \theta_0)}$. Without loss of generality, we may therefore assume that
		$$0 = \theta_0 < \theta_1 < \dots < \theta_n < 2\pi.$$
		 The proof is divided into two steps. 
		 
		 \noindent  
		\emph{Step 1 (First lower bound).} By \cite[Lemma 2 and (10)]{TCM2024}, we have $\|d_k\|_\infty \ge 1$ for every $k \ge 0$, and hence
		$$
		C_A(\Dbar, d) = \sup_{|z|\le 1} \sum_{k=0}^{n} \|d_k\|_\infty |w_k(z)| \ge \sup_{|z|\le 1} \sum_{k=0}^{n} |w_k(z)|.
		$$
		Applying the maximum modulus principle to each polynomial $w_k$, we obtain
		\begin{equation}\label{eq:lower-w}
			C_A(\Dbar, d) \ge \max_{0 \le k \le n} \sup_{|z|\le 1} |w_k(z)| = \max_{0 \le k \le n} \sup_{|z|=1} |w_k(z)|.
		\end{equation}
		Consider the $n$ zeros $z_0, \dots, z_{n-1}$ of $w_n$, and let $m$ denote the number of indices $j \in \{0, \dots, n-1\}$ such that $\theta_j \in [0, \pi]$. Since $\theta_0 = 0$ and the arguments are strictly increasing, we have $1 \le m \le n$, with $\theta_j \in [0, \pi]$ for $0 \le j \le m - 1$ and $\theta_j \in (\pi, 2\pi)$ for $m \le j \le n - 1$.
		
		For every $0 \le j \le m - 1$, we have $\sin\theta_j \ge 0$, and hence
		\[
		|-i - e^{i\theta_j}| = \sqrt{\cos^2\theta_j + (1 + \sin\theta_j)^2}   \ge \sqrt{2}.
		\]
		Applying \eqref{eq:lower-w} with $k = m \le n$ gives
		\[
		C_A(\Dbar, d) \ge |w_m(-i)| = \prod_{j=0}^{m-1} |-i - e^{i\theta_j}| \ge (\sqrt{2})^m.
		\]
		Taking logarithms yields
		\begin{equation}\label{eq:bound-m}
			\log C_A(\Dbar, d) \ge \frac{\log 2}{2}\, m.
		\end{equation}
		
		\noindent 
		\emph{Step 2 (Second lower bound and conclusion).} Set $M_n := \sup_{|z|=1} |w_n(z)| > 0$. Since $|w_n(e^{i\theta})| \le M_n$ for all $\theta \in \R$ and $\log |w_n(e^{i\theta})| = \sum_{j=0}^{n-1} \log |e^{i\theta} - e^{i\theta_j}|$ is integrable on $[\pi/3, 2\pi/3]$, taking logarithms in \eqref{eq:lower-w} with $k = n$ and averaging over $[\pi/3, 2\pi/3]$ gives
		$$
		\log C_A(\Dbar, d)
		\ge \log M_n
		\ge \frac{3}{\pi} \int_{\pi/3}^{2\pi/3} \log |w_n(e^{i\theta})|\, d\theta
		= \sum_{j=0}^{m-1} h(\theta_j) + \sum_{j=m}^{n-1} h(\theta_j),
		$$
		where the second sum is empty if $m = n$. Applying Lemma \ref{lem:h-bounds}(i) to each of the $m$ terms in the first sum, we obtain
		$$
		\sum_{j=0}^{m-1} h(\theta_j)\geq -(1 + \log 2)\, m.
		$$
		Similarly, using Lemma~\ref{lem:h-bounds}(ii) for each of the $n - m$ terms in the second sum for which $\theta_j \in (\pi, 2\pi) \subset [\pi, 2\pi]$, we get 
		$$
		\sum_{j=m}^{n-1} h(\theta_j)\geq \frac{\log 3}{4}(n - m).
		$$
		Combining the above estimates, we obtain 
		\begin{equation}\label{eq:bound-nm}
			\log C_A(\Dbar, d) \ge -(1 + \log 2)\, m + \frac{\log 3}{4}(n - m) = \frac{\log 3}{4}\, n - \left(1 + \log 2 + \frac{\log 3}{4}\right) m.
		\end{equation}
		Let us set $c_1 := \frac{\log 2}{2}$, $c_2 := 1 + \log 2$ and $c_3 := \frac{\log 3}{4}$. The bound \eqref{eq:bound-m}, together with \eqref{eq:bound-nm}, can be rewritten as
		\begin{equation*}
		\log C_A(\Dbar, d) \ge c_1 m\quad \text{and}\quad
		\log C_A(\Dbar, d) \ge c_3n-(c_2+c_3)m.
		\end{equation*}
		Hence
	$$
		\log C_A(\Dbar, d)
		\ge \frac{c_1 c_3}{c_1 + c_2 + c_3}\, n
		= \frac{\log 2 \log 3}{8 + 12\log 2 + 2\log 3}\, n.
	$$
		Exponentiating both sides completes the proof.
	\end{proof}
	
\begin{remark}
	The proof of Theorem~\ref{thm:monotone} in fact establishes the stronger inequality
	\[
	\max_{0 \le k \le n} \sup_{|z|=1} |w_k(z)| \ge \alpha^n
	\]
	for any set of $n+1$ distinct points on the unit circle in increasing angular order, without using any lower bound on $\|d_k\|_\infty$ beyond $\|d_k\|_\infty \ge 1$.  
\end{remark}	
	
	\section{Proof of Theorem~\ref{thm:roots}}
	
	Throughout this section, let $n \ge 4$, $\zeta := e^{2\pi i/n}$ and $U_n := \{1, \zeta, \dots, \zeta^{n-1}\}$. Observe that $\cond_{U_n}(z, d) = \sum_{k=0}^{n-1} \|d_k\|_\infty |w_k(z)|$ is subharmonic on $\C$ because it is a positive linear combination of the subharmonic functions $|w_k(z)|$. The maximum principle yields
	\[
	C_{U_n}(\Dbar, d) = \sup_{|z|=1} \sum_{k=0}^{n-1} \|d_k\|_\infty |w_k(z)|, \qquad \|d_k\|_\infty = \sum_{j=0}^{k} \frac{1}{|w_{k+1}'(\zeta^j)|},
	\]
	where we apply \eqref{eq:cond-def} and \eqref{eq:dk-norm} to the $n$ nodes indexed by $0, \dots, n - 1$. For any $0 \le j \le k \le n - 1$, we write
		\begin{eqnarray}
		|w_{k+1}'(\zeta^j)|
		&=& \prod_{\substack{l=0 \\ l \ne j}}^{k} |\zeta^j - \zeta^l|= \prod_{\substack{l=0 \\ l \ne j}}^{k}\big|2\sin\frac{(j-l)\pi}{n}\big|\notag\\
		&=& \left(\prod_{r=1}^{j} 2\sin\frac{\pi r}{n}\right)\left(\prod_{r=1}^{k-j} 2\sin\frac{\pi r}{n}\right),\label{eq:wprime-sin}
	\end{eqnarray}
	with empty products understood to be $1$. The estimation of $\log |w_{k+1}'(\zeta^j)|$ relies on an analysis of the function $\log(2\sin u)$.    
	
	Let us define $f(u) := \log(2\sin u)$ for $u \in (0, \pi)$ and 
	$$I(x) := \int_0^x \log(2\sin u)\, du,\quad x \in [0, \pi].$$ 
	Since $f \in L^1(0, \pi)$, the function $I$ is continuous on $[0, \pi]$. We first record some elementary integral facts.

	\begin{lemma}\label{lem:integrals}
		\begin{enumerate}
			\item[(i)] For every $\delta \in (0, \pi/2]$,
			\begin{equation}\label{eq:tail-est}
				-I(\delta) \le \delta \log\!\left(\frac{e\pi}{4\delta}\right).
			\end{equation}
			\item[(ii)] For $\gamma\in (0,\pi)$, the function $\Phi(x)=I(x)+I(\gamma-x)$ attains its minimum on $[0,\gamma]$ at $x=\gamma/2$.    
		\end{enumerate}
	\end{lemma}
	\begin{proof}
		(i) Since $\sin u \ge \frac{2u}{\pi}$ for all $u \in [0, \pi/2]$, we have $2\sin u \ge \frac{4u}{\pi}$ on $(0, \delta]$. Substituting $x = \frac{4u}{\pi}$ gives
	\begin{align*}
		-I(\delta)=&-\int_{0}^{\delta} \log(2\sin u)\, du
		\le -\int_{0}^{\delta} \log\!\left(\frac{4u}{\pi}\right) du
		= -\frac{\pi}{4} \int_{0}^{4\delta/\pi} \log x\, dx \\
		&= -\frac{\pi}{4} \left( x\log x - x \right)\Big|_{0}^{4\delta/\pi}
		= \delta \log\!\left(\frac{e\pi}{4\delta}\right).
	\end{align*}
	(ii) We first see that $\Phi(x)$ is continuous on $[0,\gamma]$ and differentiable on $(0,\gamma)$. For each $x\in (0,\gamma)$, we can write 
	$$\Phi'(x)=\log(2\sin x)-\log(2\sin (\gamma-x)).$$
	Since $\sin(\gamma-x)-\sin x=2\cos \frac{\gamma}{2}\sin(\frac\gamma 2-x)$ and $\gamma \in(0,\pi)$, it follows that $\Phi'(\gamma/2)=0$, $\Phi'(x)<0$ on $(0,\gamma/2)$ and $\Phi'(x)>0$ on $(\gamma/2,\gamma)$. The assertion follows.  	
	\end{proof}

	\begin{lemma}\label{lem:integrals-2}
		\begin{enumerate}
			\item[(i)] We have
			\begin{equation}\label{eq:catalan-int}
				\int_{0}^{\pi/4} \log(\cot u)\, du = G,
			\end{equation}
			where $G$ is Catalan's constant. 
				\item[(ii)]  For every $x\in (0, \pi/2)$, we have 
				\begin{equation}\label{eq:catalan-int-max} 
				\int_0^x \log(\cot u)\, du\leq G.
				\end{equation}
		\end{enumerate}
	\end{lemma}
	\begin{proof}
		(i) The assertion is likely known (see \cite[Formula (35)]{Stewart}).	A direct proof proceeds as follows. Substituting $x=\tan u$, we obtain
		$$
		\int_{0}^{\pi/4}\log(\cot u)\,du=-\int_{0}^{1}\frac{\log x}{1+x^2}\,dx.
		$$
		For each $x\in(0,1)$ and $N\ge 0$, consider the partial sums
		$$
		s_N(x):=\sum_{r=0}^{N}(-1)^r x^{2r}	=\frac{1-(-1)^{N+1}x^{2N+2}}{1+x^2}.
		$$
		Since $0<x<1$, we have $0\le s_N(x)\le 1$ and
		$$
		\lim_{N\to\infty}s_N(x)=\frac{1}{1+x^2}.
		$$
		Moreover,
		$$
		|s_N(x)\cdot(-\log x)|\le -\log x,\quad x\in (0,1),
		$$
		where $-\log x\in L^1(0,1)$. Thus, by the Dominated Convergence Theorem, we have
		$$
		\begin{aligned}
			-\int_0^1\frac{\log x}{1+x^2}\,dx
			&=\lim_{N\to\infty}\int_0^1s_N(x)\cdot(-\log x)\,dx
			=\sum_{r=0}^{\infty}(-1)^r
			\int_0^1x^{2r}(-\log x)\,dx\\
			&=\sum_{r=0}^{\infty}\frac{(-1)^r}{(2r+1)^2}
			=G,
		\end{aligned}
		$$
		where the last integral is evaluated by integration by parts.\\
		(ii)  Since $\log(\cot u) > 0$ on $(0, \pi/4)$ and $\log(\cot u) < 0$ on $(\pi/4, \pi/2)$, the function $x \mapsto \int_0^x \log(\cot u)\, du$ attains its maximum on $(0, \pi/2)$ at $x = \pi/4$. This completes the proof.

	\end{proof}
	
	\subsection{Proof of the lower bound in \eqref{eq:roots-bounds}}
	
	Let $m := \lfloor n/4 \rfloor \ge 1$ and $k := 2m \le n/2 \le n - 1$. Choosing $j = m$ and $z^* := e^{i(\pi + \frac{\pi(k-1)}{n})} \in \partial\Dbar$, we have
	\begin{equation}\label{eq:first.3.1}
	C_{U_n}(\Dbar, d) \ge \|d_k\|_\infty |w_k(z^*)| \ge \frac{|w_k(z^*)|}{|w_{k+1}'(\zeta^m)|}.
	\end{equation}
The proof is divided into three steps.

	\noindent
	\emph{Step 1. Lower bound on $|w_k(z^*)|$.} For each $0 \le l \le k - 1$, set $u_l := \frac{\pi(2l - (k-1))}{2n}$. Since $|2l - (k-1)| \le k - 1 < \frac{n}{2}$, we have $|u_l| < \frac{\pi}{4}$, and hence $\cos u_l > 0$. Direct calculation yields
	$$
	|z^* - \zeta^l|
	= \left|-e^{i\frac{\pi(k-1)}{n}} - e^{i\frac{2\pi l}{n}}\right|
	= \left|1 + e^{i\frac{\pi(2l - (k-1))}{n}}\right|
	= 2\cos u_l.
	$$
	Consequently, 
	\begin{equation}\label{eq:log.numer}
	\log |w_k(z^*)|=\sum_{l=0}^{k-1} \log(2\cos u_l)= \sum_{l=0}^{k-1} g(u_l),
	\end{equation}
	where we set $g(u) := \log(2\cos u)$. The intervals $I_l:=\left[u_l-\frac{\pi}{2n},\,u_l+\frac{\pi}{2n}\right]$, $l=0,\ldots,k-1$, are consecutive, each of length $\frac{\pi}{n}$. They form a partition of
	$$
	\left[-\frac{\pi k}{2n},\,\frac{\pi k}{2n}\right]
	=\left[-\frac{\pi m}{n},\,\frac{\pi m}{n}\right]
	\subset\left[-\frac{\pi}{4},\,\frac{\pi}{4}\right].
	$$
	Since $g''(u) = -1/\cos^2 u < 0$ for every $u\in (-\pi/2, \pi/2)$, $g$ is concave on $(-\pi/2, \pi/2)$. It follows that $g(u) \le g(u_l) + g'(u_l)(u - u_l)$ for all $u \in I_l$. This estimate enables us to write 
	\begin{equation}\label{eq:es.eachterm}
	\int\limits_{I_l} g(u)\, du \le \int\limits_{u_l-\pi/(2n)}^{u_l+\pi/(2n)} \big(g(u_l) + g'(u_l)(u - u_l)\big)\,du=  \frac{\pi}{n} g(u_l),\quad 0\leq l\leq k-1.
	\end{equation}
	Combining relations \eqref{eq:log.numer} and \eqref{eq:es.eachterm}, we obtain 
	\begin{equation}\label{eq:lower-wk}
		\log |w_k(z^*)| \ge \frac{n}{\pi} \int_{-\pi m/n}^{\pi m/n} \log(2\cos u)\, du = \frac{2n}{\pi} \int_{0}^{\pi m/n} \log(2\cos u)\, du.
	\end{equation}
	
	\noindent
	\emph{Step 2. Upper bound on $|w_{k+1}'(\zeta^m)|$.} By \eqref{eq:wprime-sin} with $j = k - j = m$, we have 
	\begin{equation}\label{eq:boud.log.deno}
	\log |w_{k+1}'(\zeta^m)| = 2\sum_{r=1}^{m} f\bigl(\frac{\pi r}{n}\bigr).
	\end{equation}
	 Because $f$ is increasing on $(0, \pi/2]$ and $\frac{\pi m}{n} \le \frac{\pi}{4}$, we have $\frac{\pi}{n} f\bigl(\frac{\pi r}{n}\bigr) \le \int_{\pi r/n}^{\pi(r+1)/n} f(u)\, du$ for every $1 \le r \le m - 1$, while $f\bigl(\frac{\pi m}{n}\bigr) \le \log \sqrt 2$. It follows that 
	 \begin{eqnarray}
	 	\frac{\pi}{n} \sum_{r=1}^{m} f\!\left(\frac{\pi r}{n}\right)
	 	&\le& \int_{\pi/n}^{\pi m/n} f(u)\, du + \frac{\pi}{n}\log \sqrt 2 \notag\\
	 	&=& I\!\left(\frac{\pi m}{n}\right) - \int_{0}^{\pi/n} f(u)\, du + \frac{\pi}{n}\log \sqrt 2 \notag\\
	 	&\le& I\!\left(\frac{\pi m}{n}\right) + \frac{\pi}{n}\log\!\left(\frac{en}{4}\right) + \frac{\pi}{n}\log \sqrt 2\notag\\
	 	&=& I\!\left(\frac{\pi m}{n}\right) + \frac{\pi}{n}\log\!\left(\frac{en}{2\sqrt 2}\right),\label{eq:est.rhs}
	 \end{eqnarray}
where we use \eqref{eq:tail-est} with $\delta = \frac{\pi}{n} \le \frac{\pi}{4}$ in the third relation. 
From \eqref{eq:boud.log.deno} and  \eqref{eq:est.rhs}, we arrive at
	\begin{equation}\label{eq:upper-wprime}
		\log |w_{k+1}'(\zeta^m)| \le \frac{2n}{\pi} \int_{0}^{\pi m/n} \log(2\sin u)\, du + 2\log\!\left(\frac{en}{2\sqrt 2}\right).
	\end{equation}
	
	\noindent
	\emph{Step 3. Combining the estimates.} Subtracting \eqref{eq:upper-wprime} from \eqref{eq:lower-wk} yields
	$$
	\log \frac{|w_k(z^*)|}{|w_{k+1}'(\zeta^m)|}
	\ge \frac{2n}{\pi} \int_{0}^{\pi m/n} \log(\cot u)\, du - 2\log\!\left(\frac{en}{2\sqrt 2}\right).
	$$
	Observe that, for every $n \ge 4$, we have $\frac{m}{n} \ge \frac{1}{7} > \frac{1}{8}$ and $0 \le \frac{\pi}{4} - \frac{\pi m}{n} < \frac{\pi}{n}$. Because $\log(\cot u)$ is decreasing on $(0, \pi/2)$ and $\cot\frac{\pi}{8} = 1 + \sqrt{2}$, we have $$\log(\cot u) \le \log(1 + \sqrt{2}),\quad u\in [\frac{\pi m}{n}, \frac{\pi}{4}] \subset [\frac{\pi}{8}, \frac{\pi}{4}].$$ Using \eqref{eq:catalan-int}, we obtain
	\begin{align*}
		\frac{2n}{\pi} \int_{0}^{\pi m/n} \log(\cot u)\, du
		&= \frac{2G}{\pi} n - \frac{2n}{\pi} \int_{\pi m/n}^{\pi/4} \log(\cot u)\, du \\
		&\ge \frac{2G}{\pi} n - \frac{2n}{\pi}\left(\frac{\pi}{4} - \frac{\pi m}{n}\right)\log(1 + \sqrt{2})\\
		&\ge \frac{2G}{\pi} n - 2\log(1 + \sqrt{2}).
	\end{align*}
	Consequently,
	\begin{equation}\label{eq:last.3.1}
	\log \frac{|w_k(z^*)|}{|w_{k+1}'(\zeta^m)|}\ge \frac{2G}{\pi} n - 2\log(1 + \sqrt{2})-2\log\!\left(\frac{en}{2\sqrt 2}\right). 
	\end{equation}
	Combining \eqref{eq:first.3.1} and \eqref{eq:last.3.1} we obtain the lower bound in \eqref{eq:roots-bounds}
	\[
	C_{U_n}(\Dbar, d) \ge \frac{8}{e^2(1 + \sqrt{2})^2}\, n^{-2}\, e^{\frac{2G}{\pi} n}.
	\]
	
	\subsection{Proof of the upper bound in \eqref{eq:roots-bounds}}
	
	Fix $k \in \{1, \dots, n - 1\}$.
	
	\noindent
	\emph{Step 1. Upper bound on $|w_k(z)|$.} Let $z = e^{i\theta}$ with $\theta \in \R$. If $z \in \{1, \zeta, \dots, \zeta^{k-1}\}$, then $|w_k(z)| = 0$ and the desired bound is trivial. Hence, we assume that $z \notin \{1, \zeta, \dots, \zeta^{k-1}\}$. Since $|e^{i\theta} - \zeta^l| = 2\big|\sin\frac{\theta - 2\pi l/n}{2}\big|$ for every $0\leq l\leq k-1$, we have
	\begin{equation*}
	\log |w_k(e^{i\theta})|=\sum_{l=0}^{k-1} \log\big( 2\big|\sin\frac{\theta - 2\pi l/n}{2}\big|\big).
	\end{equation*}
	 For each $0 \le l \le k - 1$, the quantity $\frac{\theta - 2\pi l/n}{2} - \frac{\pi}{2}$ cannot be congruent to $\frac{\pi}{2} \pmod \pi$, otherwise $\theta - \frac{2\pi l}{n} \equiv 0 \pmod{2\pi}$, meaning $e^{i\theta} = \zeta^l$. Hence there is a unique $v_l \in (-\pi/2, \pi/2)$ satisfying $v_l \equiv \frac{\theta - 2\pi l/n}{2} - \frac{\pi}{2} \pmod \pi$, so that
	$$
	 2\big|\sin\frac{\theta - 2\pi l/n}{2}\big| = 2\big|\sin\!\left(v_l + \frac{\pi}{2}\right)\big| = 2\cos |v_l|,\quad 0\leq l\leq k-1.
	$$
	Whenever $k \ge 2$ and $0 \le a < b \le k - 1 \le n - 2$, we have $1 \le b - a \le n - 2$, and hence $\frac{\pi}{n} \le \frac{\pi(b-a)}{n} \le \pi - \frac{2\pi}{n}$. Since $v_a - v_b \equiv \frac{\pi(b-a)}{n} \pmod \pi$, it follows that
	\[
	|v_a - v_b| \ge \frac{\pi}{n}.
	\]
	Arrange the values $|v_0|, \dots, |v_{k-1}|$ in nondecreasing order as $0 \le r_0 \le r_1 \le \dots \le r_{k-1} < \frac{\pi}{2}$. Clearly $r_0 \ge 0$. For any $1 \le j \le k - 1$, the closed interval $[-r_j, r_j]$ contains at least $j + 1$ of the points $v_l$. Ordering them as $y_0 < y_1 < \dots < y_j$ and using $y_{s+1} - y_s \ge \frac{\pi}{n}$ for $0 \le s \le j - 1$, we get
	\[
	2r_j \ge y_j - y_0 = \sum_{s=0}^{j-1} (y_{s+1} - y_s) \ge \frac{\pi j}{n},
	\]
	so $r_j \ge \frac{\pi j}{2n}$ for every $0 \le j \le k - 1$.
	
	Because $g(u)=\log(2\cos u)$ is decreasing on $[0, \pi/2)$ and $\frac{\pi j}{2n} \le r_j < \frac{\pi}{2}$, comparing the sum over $1 \le j \le k - 1$ with an integral yields
	\begin{align*}
	\log |w_k(e^{i\theta})|
	&= \sum_{l=0}^{k-1} \log(2\cos |v_l|)=\sum_{j=0}^{k-1} \log(2\cos r_j)
	\le \sum_{j=0}^{k-1} \log\!\left(2\cos\frac{\pi j}{2n}\right)\\
	&\le \log 2 + \frac{2n}{\pi} \int_{0}^{\frac{\pi(k-1)}{2n}} \log(2\cos u)\, du\\
	&=\log 2 + \frac{2n}{\pi} \int_{0}^{\frac{\pi k}{2n}} \log(2\cos u)\, du-\frac{2n}{\pi}\int_{\frac{\pi(k-1)}{2n}}^{\frac{\pi k}{2n}} \log(2\cos u)\, du,
	\end{align*}
	which holds also when $k = 1$. Next, since $\log(2\cos u)$ is decreasing on $[0, \pi/2)$, we have 
	$$
	-\int_{\frac{\pi(k-1)}{2n}}^{\frac{\pi k}{2n}} \log(2\cos u)\, du
	\le -\int_{\frac{\pi}{2} - \frac{\pi}{2n}}^{\frac{\pi}{2}} \log(2\cos u)\, du
	= -\int_{0}^{\frac{\pi}{2n}} \log(2\sin v)\, dv
	\le \frac{\pi}{2n} \log\!\left(\frac{en}{2}\right),
	$$
	where we use \eqref{eq:tail-est} with $\delta = \frac{\pi}{2n}$ in the third relation.  
	Consequently, uniformly for $|z| = 1$,
	\begin{equation}\label{eq:upper-wk}
		\log |w_k(z)| \le \log 2 + \log\!\left(\frac{en}{2}\right) + \frac{2n}{\pi} \int_{0}^{\frac{\pi k}{2n}} \log(2\cos u)\, du.
	\end{equation}
	
	\noindent
	\emph{Step 2. Upper bound on $\|d_k\|_\infty$.} Applying \eqref{eq:wprime-sin}, we obtain 
	\begin{equation}\label{eq:step2.est1}
	\log |w_{k+1}'(\zeta^j)| = S(j) + S(k - j),\quad 0\leq j\leq k,
	\end{equation}
	where $S(m) := \sum_{r=1}^{m} f\bigl(\frac{\pi r}{n}\bigr)$ for $1 \le m \le n - 1$ and $S(0) = 0$. We need to estimate $S(m)$. Set $M := \lfloor n/2 \rfloor$. It is obvious that $0< \pi M/n\leq \pi/2<\pi (M+1)/n<\pi $. Hence $f(u)$ is increasing on $(0, \pi M/n]$ and decreasing on $[\pi(M+1)/n, \pi)$. We consider two cases. 
	
	 \noindent
	{\em Case 1.} If $0 < m \le M$, then $\frac{\pi m}{n} \le \frac{\pi}{2}$, so $f$ is increasing on $(0, \pi m/n]$. Thus $$\frac{\pi}{n} f\bigl(\frac{\pi r}{n}\bigr) \ge \int_{\pi(r-1)/n}^{\pi r/n} f(u)\, du,\quad 1 \le r \le m,$$ 
	which gives 
	$$\frac{\pi}{n} S(m) \ge \int_0^{\pi m/n} f(u)\, du = I\bigl(\frac{\pi m}{n}\bigr).$$
	
	\noindent
	{\em Case 2.} If $M < m \le n - 1$, then $\frac{\pi(M+1)}{n} > \frac{\pi}{2}$ and $\frac{\pi(m+1)}{n} \le \pi$. Since $f(u)$ is increasing on $(0, \pi M/n]$ and decreasing on $[\pi(M+1)/n, \pi)$, we can write
		\begin{align*}
		\frac{\pi}{n} S(m)
		&= \frac{\pi}{n}\sum_{r=1}^{M} f\bigl(\frac{\pi r}{n}\bigr)+ \frac{\pi}{n}\sum_{r=M+1}^{m} f\bigl(\frac{\pi r}{n}\bigr)\\
		&\ge \int_{0}^{\frac{\pi M}{n}} f(u)\, du + \int_{\frac{\pi(M+1)}{n}}^{\frac{\pi(m+1)}{n}} f(u)\, du \\
		&= I\!\left(\frac{\pi m}{n}\right) + \int_{\frac{\pi m}{n}}^{\frac{\pi(m+1)}{n}} f(u)\, du - \int_{\frac{\pi M}{n}}^{\frac{\pi(M+1)}{n}} f(u)\, du.
	\end{align*}
		Since $f(u) \le \log 2$ on $(0, \pi)$, we have $-\int_{\pi M/n}^{\pi(M+1)/n} f(u)\, du \ge -\frac{\pi}{n}\log 2$. Moreover, since $f$ is decreasing on $[\pi/2, \pi)$ and $\frac{\pi}{2} < \frac{\pi m}{n} < \frac{\pi(m+1)}{n} \le \pi$, we have 
		$$
		\int_{\frac{\pi m}{n}}^{\frac{\pi(m+1)}{n}} f(u)\, du
		\ge \int_{\pi - \frac{\pi}{n}}^{\pi} f(u)\, du
		= \int_{0}^{\frac{\pi}{n}} f(\pi-u)\, du=\int_{0}^{\frac{\pi}{n}} f(u)\, du
		\ge -\frac{\pi}{n} \log\!\left(\frac{en}{4}\right),
		$$
		where we use \eqref{eq:tail-est} for $\delta = \frac{\pi}{n}$ in the last relation. 
		
		Combining these estimates gives 
		$$\frac{\pi}{n} S(m) \ge I\bigl(\frac{\pi m}{n}\bigr) - \frac{\pi}{n}\log\bigl(\frac{en}{2}\bigr).$$	
	 
	Since $\log\bigl(\frac{en}{2}\bigr) > 0$ and $S(0)=0$, we conclude that in both cases, for every $0 \le m \le n - 1$,
	\begin{equation}\label{eq:step2.est2}
	S(m) \ge \frac{n}{\pi} I\!\left(\frac{\pi m}{n}\right) - \log\!\left(\frac{en}{2}\right).
	\end{equation}
	Combining \eqref{eq:step2.est1} and \eqref{eq:step2.est2}, for $0\leq j\leq k$, we obtain
	\begin{align*}
	\log |w_{k+1}'(\zeta^j)| 
	&= S(j) + S(k - j)\\
	& \ge  \frac{n}{\pi}I\!\left(\frac{\pi j}{n}\right)+ \frac{n}{\pi}I\!\left(\frac{\pi (k-j)}{n}\right) - 2\log\!\left(\frac{en}{2}\right)\\
	& \ge \frac{2n}{\pi} I\!\left(\frac{\pi k}{2n}\right) - 2\log\!\left(\frac{en}{2}\right),
	\end{align*}
	where we use Lemma \ref{lem:integrals}(ii) in the third relation. Summing the resulting upper bounds on $|w_{k+1}'(\zeta^j)|^{-1}$ over $j = 0, \dots, k$ in \eqref{eq:dk-norm} yields
	\begin{equation}\label{eq:upper-dk}
		\log \|d_k\|_\infty \le \log(k + 1) + 2\log\!\left(\frac{en}{2}\right) - \frac{2n}{\pi} \int_{0}^{\frac{\pi k}{2n}} \log(2\sin u)\, du.
	\end{equation}
	
	\noindent
	\emph{Step 3. Upper bound on the condition number.} Adding \eqref{eq:upper-wk} and \eqref{eq:upper-dk} gives, for every $1 \le k \le n - 1$,
	$$
	\log\!\left(\|d_k\|_\infty \sup_{|z|=1} |w_k(z)|\right)
	\le \log(2(k + 1)) + 3\log\!\left(\frac{en}{2}\right) + \frac{2n}{\pi} \int_{0}^{\frac{\pi k}{2n}} \log(\cot u)\, du.
	$$
	Since $0<\pi k/(2n)<\pi/2$, \eqref{eq:catalan-int-max} gives 
	$$\int_{0}^{\frac{\pi k}{2n}} \log(\cot u)\, du\leq G.$$
	Consequently, 
		$$
	\log\!\left(\|d_k\|_\infty \sup_{|z|=1} |w_k(z)|\right)
	\le \log(2(k + 1)) + 3\log\!\left(\frac{en}{2}\right) + \frac{2n}{\pi} G.
	$$
	 Using $k + 1 \le n$, it follows that
	\[
	\|d_k\|_\infty \sup_{|z|=1} |w_k(z)| \le 2n \left(\frac{en}{2}\right)^3 e^{\frac{2G}{\pi} n} = \frac{e^3}{4}\, n^4\, e^{\frac{2G}{\pi} n}.
	\]
	The same bound holds trivially for $k = 0$ because $\|d_0\|_\infty |w_0(z)| = 1$. Summing over $k = 0, \dots, n - 1$ establishes the upper bound in \eqref{eq:roots-bounds}:
	\[
	C_{U_n}(\Dbar, d) \le \sum_{k=0}^{n-1} \|d_k\|_\infty \sup_{|z|=1} |w_k(z)| \le \frac{e^3}{4}\, n^5\, e^{\frac{2G}{\pi} n}.
	\]
	Finally, taking $n$-th roots in \eqref{eq:roots-bounds} and letting $n \to \infty$ yields $\lim_{n\to\infty} C_{U_n}(\Dbar, d)^{1/n} = e^{2G/\pi}$. The proof of Theorem~\ref{thm:roots} is complete.

\end{document}